# Implicit Mechanisms in Mathematics Assessment: A Gendered Didactic Analysis through an approach of mathematical affect

Chloé Brismontier[1]

[1]Paris Cité University, Faculty of Mathematics, Paris, France; chloe.brismontier@etu.u-paris.fr

*This article investigates early gender bias in mathematics performance in France, as highlighted by national statistical studies from grade 1. It focuses on arithmetic problem-solving and analyses the management of evaluative episodes in regular classrooms through learning regulations. The study combines quantitative and qualitative analyses of 431 teacher–pupil interactions, using a didactic framework that articulates the didactic contract in assessment with an approach centred on mathematical affect. This perspective provides an innovative framework for examining how regulations shape pupils’ representations of mathematical activity, and how these interpretations may either support or hinder the development of an adaptive stance in response to different evaluative logics.*

## Introduction

This article presents a case study aiming to highlight implicit mechanisms likely to lead to differentiation in pupils’ mathematical activity according to their gender. To this end, the management of evaluative episodes is analysed through the didactic contract in assessment proposed by Sayac (2017). Within this perspective, evaluative episodes are considered as specific moments of teaching sessions during which pupils are confronted in order to assess a state of knowledge related to prescribed or taught knowledge or skills. The corpus of this study consists of informal evaluative episodes observed during regular arithmetic problem-solving sessions in a grade 1 classroom.

The interest in examining gender in the management of these evaluative episodes is situated within the current French context marked by inequalities in mathematics performance according to gender. Since the introduction of national assessments in 2018, numerous statistical analyses have documented the existence of a persistent and increasing performance gap throughout schooling, to the disadvantage of girls. This gap is visible from the first four months of compulsory schooling (Martinot et al., 2025). However, the French mathematics didactic research community highlights the inadequacy of national assessments for evaluating pupils’ knowledge or revealing their difficulties (Grapin & Mounier, 2020). Indeed, these assessments are mainly designed to position pupils according to achievement thresholds based on responses to multiple-choice questionnaires. The format of these national assessments, as well as their associated statistical treatments, does not allow for an understanding of what is at stake qualitatively in pupils’ mathematical activity.

In order to provide elements for interpreting these performance gaps, a didactic analysis structured around an approach to mathematical affect is proposed. The evaluative episodes analysed were recorded during the 2024–2025 school year, after the first four months of compulsory schooling and the second administration of national assessments in January, between February and April 2025. The following question guides this analysis: What implicit mechanisms in the management of evaluative episodes may lead to differentiation in pupils’ mathematical activity according to their gender?

# Theoretical framework

The theoretical grounding of the analysis of this case study is rooted both in the didactic contract in assessment and in a theoretical approache to mathematical affect in problem solving. The analysis is conducted using an adapted didactic analysis tool for interactive regulations in formative assessment.

## Didactic contract in assessment

Within the framework of the didactic contract in assessment, the management of the evaluative episode is an integral part of the teacher’s assessment practices and relies on the teacher’s evaluative logic (e.g., the design of assessment materials and grading). It can be characterised by the regulation of pupils’ learning (Sayac, 2017, pp. 77–79) and by the teacher’s professional and didactic judgements in assessment (PDJA) (Sayac, 2017, pp. 82–87). PDJA are the judgements that teachers are able to formulate, with discernment and intelligibility, based on their pupils’ productions and in relation to their evaluative logic. Their formulation relies on the teacher’s disciplinary, didactic, and professional knowledge, as well as on individual factors (beliefs and representations about assessment, conceptions of learning, and assessment experiences). Within the framework of the analysis conducted in this article, PDJA are analysed exclusively through regulations. The regulations considered are the verbal exchanges between the teacher and one of their pupils when the latter’s knowledge or know-how is being assessed with the aim of regulating their learning.

## Mathematical affect

In order not to restrict regulations to the cognitive dimension of pupils’ mathematical activity, the dimension of mathematical affect is taken into account. Indeed, although certain personal determinants are mentioned in French didactic theories, they are rarely analysed in relation to the cognitive dimension of mathematical activity. This dimension is defined as the set of cognitive mechanisms and processes that enable an individual’s cognitive activity during mathematical practices or the acquisition of mathematical knowledge (Duval, 1996). However, research in mathematics education has extensively discussed the links between the cognitive dimension and the affective dimension in mathematical problem-solving. More specifically, the theoretical approach to mathematical affect in problem-solving proposed by DeBellis and Goldin (2006) includes emotions, attitudes, beliefs and values/morals/ethics related to mathematics in order to describe types of relationships between the two dimensions that influence thinking about mathematics, engagement in mathematics, and the emotions experienced during mathematical activity. This approach justifies the focus on mathematical affect in the regulation of learning during evaluative episodes, as these regulations influence pupils’ representations of mathematical tasks, their representations of the teacher’s expectations, and their engagement in assessment situations.

## Analysis tool

The analysis of the management of evaluative episodes relies on the modelling of interactive regulations on knowledge in formative assessment proposed by Kiwan-Zacka and Roditi (2022). Based on their analytical tool, interactive regulations are configured as an “information–action” pair (Info;Action), from which categories of didactic regulations are constructed. Information corresponds to the teacher’s interpretation of the pupil’s production, while action corresponds to an intervention by the teacher on the situation, aimed at regulating learning. Each piece of information and each action may concern a knowledge (K), a procedure (P), or a result (R), leading to the following nine categories of didactic regulations: K–K, K–P, K–R, P–K, P–P, P–R, R–K, R–P, and R–R. The same model (Info;Action) is used in this case study and extended to other categories of information and action:

- Affective (A), when an information or an action relate to a component of mathematical affect (emotions, attitudes, beliefs and values/morals/ethics) or to the pupil’s self-regulation;
- Pedagogical (Peda), when an information or an action relate to the context, instructions, organisation, temporal modalities, or pedagogical choices related to the session, independently of the mathematical task;
- PDJA, when an information or an action relate to ways of thinking about, designing, or managing an evaluative episode.

In total, 36 categories of regulations are considered in the analysis of the management of evaluative episodes in arithmetic problem-solving. The objective is to observe the variety and variability of these regulations, which may reveal implicit mechanisms of differentiation in pupils’ mathematical activity according to their gender.

## Methods

The corpus of this study consists of seven arithmetic problem-solving sessions filmed in grade 1 classrooms during the 2024–2025 school year, between February and April 2025. These sessions were conducted by seven different female teachers working in schools in the Valenciennes area. The sessions, lasting between 30 and 45 minutes, were conducted according to the teachers’ regular practices. The corpus includes 448 teacher–pupil interactions corresponding to informal evaluative episodes.

The interactions were fully transcribed and then segmented into units of analysis. Each unit corresponds to a regulation defined as (Info;Action). A new unit is identified each time there is a change in the information mobilised or in the action carried out by the teacher, including within the same exchange with a pupil. Each regulation is coded using a structured analysis grid. The variables collected describe both didactic variables related to the mathematical task (the mathematical operation under study, typology and sub-typology according to Vergnaud (1990)), the pupil (identifier and gender), as well as the characteristics of the interaction. These include the information mobilised and the action carried out by the teacher, as well as the stage of the pupil’s problem-solving process at the moment of the interaction, as defined by Mounier and al. (2024). These stages are: understanding, modelling, mathematical analysis, formulating a result, interpretation, communication. From the variables “information” and “action”, a composite information–action variable is constructed in order to characterise the regulations. After data processing and cleaning, 431 interactions were retained for the analyses, corresponding to 41 distinct mathematical problems. The ratio of interactions to participants is slightly higher for boys than for girls, with 253 interactions for 43 boys (about 5.9 interactions per pupil) compared to 178 interactions for 35 girls (about 5.1 interactions per pupil).

The analysis first relies on the construction of contingency tables to examine the relationships between the composite information–action variable and the didactic variables, as well as the pupil’s gender. These relationships are tested using chi-square tests of independence and log-linear analyses. Given the presence of low frequencies in some categories, p-values are estimated using Monte Carlo simulation. Effect size is assessed using Cramer’s V, and an analysis of standardized residuals is conducted to identify local deviations from independence.

## Results

The results of the analysis are organized into three subsections. First, the relationships between didactic variables and regulations are analysed in order to identify the effects of problem characteristics on regulations. Second, particular attention is paid to differences according to pupils’ gender, based on global analytical results and then on local analytical results. All these analyses aim to highlight regularities in the management of evaluative episodes that may contribute to identifying implicit mechanisms of differentiation in pupils’ mathematical activity according to their gender.

### Relationship between didactic variables and categories of regulations

In order to examine the relationships between the didactic characteristics of problems and the categories of regulations observed, several chi-square tests of independence were conducted.

First, a chi-square test of independence revealed a significant association, with a moderate effect size, between the type of mathematical operation under study and the categories of regulations, $\chi^2 = 117.01$, $p < .001$, Cramer's $V = .37$. This result indicates that the distribution of regulation categories varies according to the type of mathematical operation engaged in by pupils. More specifically, iterative additions are associated with both a higher frequency of regulations (iterative additions: 281; subtractive operations: 94; additive operations: 56) and a greater diversity of regulation categories (iterative additions: 30; subtractive operations: 22; additive operations: 22). This distribution can be interpreted in light of the learning progression in Grade 1 (Bulletin officiel, 2020), where pupils are, at the time of assessment, being introduced to multiplicative problem structures, particularly through iterative addition. As these structures remain relatively unfamiliar, they tend to generate more frequent and varied regulatory activity. Within multiplicative problem structures, affective regulations (A;A), knowledge validation regulations (K;R), and judgements about knowledge (K;PDJA) account respectively for 18.5%, 17.8%, and 7.1% of the observed regulations. In contrast, additive problem structures involving additive operations—whose mastery is expected at this stage of the school year—more frequently give rise to regulations focused on the validation of knowledge or results, namely (K;R) and (R;R), as well as affective regulations (A;A), representing respectively 19.6%, 10.7%, and 12.5% of the observed regulations. Finally, additive problem structures involving subtractive operations occupy an intermediate position within the learning trajectory. As their mastery is still being consolidated, they are more frequently associated with didactic regulations such as a return to the procedure based on a result (R;P) (13.8%), a gain or a transition to another knowledge (K;K) (10.6%), and a validation of result (R;R) (9.6%).

Second, a chi-square test of independence indicated a significant association, with a moderate effect size, between the stage of the pupil’s problem-solving process and the categories of regulations, $\chi^2 = 572.55$, $p < .001$, Cramer's $V = .47$. This result indicates that the observed regulations are distributed differently depending on the stage of the problem-solving process. Based on Table 1, the substantial variability of regulations, both in terms of their nature and their relative distribution, is highlighted through the three most frequent regulations for each stage.

**Table 1: Distribution of the most frequent regulations according to stages of the problem-solving process (percentage within stage, n = 431)**

| | 1st most frequent regulations | | 2nd most frequent regulations | | 3rd most frequent regulations | |
|---|---|---|---|---|---|---|
| Stage | (Info;Action) | % | (Info;Action) | % | (Info;Action) | % |
| Understanding | (K;R) | 33.3% | (K;K) | 15.7% | (K;PDJA) | 10.2% |
| Modelling | (A;A) | 15.1% | (P;P) | 9.7% | (P;PDJA) | 8.6% |
| Mathematical analysis | (K;R) | 20.3% | (R;P) | 12.2% | (P;P) | 10.8% |
| Formulating a result | (R;PDJA) | 31% | (K;PDJA) | 10.3% | (R;P) | 10.3% |
| Interpretation | (R;P) | 26.8% | (P;P) | 12.2% | (A;A) | 9.8% |
| Communication | (R;P) | 33.3% | (R;R) | 24.2% | (A;A) | 9.1% |

Overall, the distribution of regulations outlines a model of the knowledge that teachers draw upon for assessment, according to the stage of pupils’ problem-solving activity. Indeed, the hypothesis of equal probability is not uniform (3% per category of learning regulations). Regulations related to the cognitive dimension of pupils’ mathematical activity are distinctive depending on the stage, whereas those linking the affective and cognitive dimensions are specific to the modelling stage and to the final stages of the problem-solving process. Regarding the actions carried out by the teachers in relation to their evaluative logic, these are mainly concentrated at the level of the stage of formulating a result. Pupils’ interpretations of what constitutes mathematical activity, as well as the implicit rules of the didactic contract in assessment, are most likely to be shaped at this stage of the problem-solving process, and to a lesser extent during the understanding and modelling stages.

## Global differences in the distribution of regulations according to gender

In addition, log-linear analyses were conducted to examine whether these relationships varied according to pupils’ gender. Based on the distribution of regulations according to the different didactic variables and gender, differences in frequencies can be observed. However, the results of the log-linear analyses do not reveal any significant interaction between the mathematical operation under study, gender, and categories of regulations, $\Delta\chi^2(60) = 64.50$, $p = .322$. Similarly, no significant interaction is observed between the composite variable of the mathematical operation practiced and typology of problems, gender, and regulations, $\Delta\chi^2(90) = 81.87$, $p = .717$, nor between the problem-solving process, gender, and regulations, $\Delta\chi^2(180) = 87.82$, $p > .99$.

Overall, these results indicate that the structure of the observed regulations is primarily determined by the didactic variables characterising arithmetic problems and by the stages of the problem-solving process. These also suggest that gender differences do not operate at a global structural level. However, local disparities in the distribution of regulations between girls and boys emerge from the descriptive statistical analysis. A closer examination of these distributions, through the analysis of local deviations, makes it possible to identify implicit mechanisms that may contribute to differentiation in pupils’ mathematical activity according to their gender.

## Local differences in the distribution of regulations according to gender

The analysis of standardized residuals from the chi-square tests allows for the identification of significant local deviations in the distribution of regulations according to pupils’ gender. These analyses provide a more refined understanding than global tests, by highlighting over- and under-representations of certain regulations.

First, the analysis of regulations according to gender highlights several significant differences. Affective regulations are significantly over-represented among boys ($z = 2.52$). Here is an excerpt from a transcript representative of an affective regulation involving a boy:

Boy: I know I’m going to finish, I know. […]. I’ve finished.
Teacher: Instead of hiding it, try to help your classmates find theirs.

Conversely, didactic regulations focused on knowledge are more associated with girls ($z = 2.18$). These regulations appear mainly during the stage of understanding ($z = 4.98$), where there is also an over-representation of knowledge validation (K;R) ($z = 2.90$). In addition, girls are strongly associated with affective regulations outside the identified stages ($z = 5.51$). Here is an excerpt from a transcript of an evaluative episode involving a girl with (K;R) didactic regulations during the stage of understanding:

Teacher: So how much money do I have left after this purchase? At the beginning, how much did I have?
Girl: 18 euros.
Teacher: 18 euros in my wallet. I bought a watch that costs…
Girl: 19 euros.
Teacher: No.
Girl: Uh, 9 euros.
Teacher: 9 euros. So you need to find the correct operation to know how much remains in your wallet at the end. Okay?
Girl: You have to remove.
Teacher: Exactly.

Similarly, certain regulations involving pupils’ procedures show notable differences. (P;Peda) regulations are over-represented among girls ($z = 2.07$), while (P;K) didactic regulations are more associated with boys, without reaching the significance threshold ($z = 1.71$). Regarding over-representations of regulations involving PDJA, these appear among girls at specific moments of mathematical activity. They are particularly marked during the formulation of a result with regulations (R;PDJA) ($z = 4.93$), as well as during understanding with (K;PDJA) regulations ($z = 2.30$) and (Peda;PDJA) regulations ($z = 2.10$). Here is an excerpt from a transcript of an evaluative episode involving a girl with (R;PDJA) regulations during the formulation of a result:

Teacher: So, you have the correct answer, but what bothers me is how you wrote your operation. I would like you to write it in such a way that the answer comes at the end—after the equals sign. Here, the answer is not after the equals sign. You have written a hole operation. But I would like you to find a calculation that equals the answer we are looking for. So, the numbers are correct, but they need to be arranged differently. Do you remember? We have already done this. Reorganise your calculation so that it equals your answer. What is your answer?

Girl: 12.

Teacher: Well, you see, you are telling me it is 12 because 12 is next to the equals sign. But 12 is not the answer. We already had 12 as given information. We know that at the end, 12 remains. What we want to find out is how much there was at the beginning. How much was there at the beginning?

Girl: 16.

Teacher: 16. So, I want a calculation that equals 16. Do you understand?

Girl: Yes.

Teacher: Try to organise it differently.

Among boys, PDJA-related regulations appear more diffuse and less structured across stages.

# Conclusion

These differentiated patterns of learning regulations according to pupils’ gender can be interpreted in light of the didactic contract in assessment. Insofar as they potentially contribute to shaping pupils’ representations of mathematical activity and mathematical assessment. When interactions with girls mainly focus on: the validation of knowledge, the understanding of the task, or the explicit formulation of assessment criteria; they may reinforce a normative interpretation of mathematical activity in assessment situations, favouring the use of superficial strategies, as defined by Mounier et al. (2024). Conversely, affective regulations and didactic regulations observed with boys are more numerous, with a homogeneous distribution of PDJA-related regulation across stages. These elements may foster engagement in mathematical activity supported by involvement and work on procedures. Within these interactions, boys also appear to be in a position to negotiate expectations and certain evaluative logics of the teacher, contributing to a negotiated interpretation of mathematical activity. These two possible interpretations of mathematical activity may contribute to the performance gaps observed in national assessments. A more normative interpretation may lead to a focus on conformity to perceived expectations and validation of expected answers in line with the teacher’s evaluative logic. Conversely, a less normative interpretation, more focused on procedures and pupils’ self-regulation, may support more adaptive engagement in mathematical tasks and a more appropriate interpretation of evaluative norms in national assessments.

This article extends previous didactic research that aims to provide insight into the interpretation of gender bias in standardized French national assessments in mathematics. Such bias constitutes a complex phenomenon, shaped by multiple mechanisms, including evaluative biases that contribute to differential outcomes. Addressing this complexity requires the mobilization of approaches that complement mathematics didactics, in order to investigate other implicit mechanisms underlying gendered differentiation in pupils’ mathematical activity.

# References

*Bulletin officiel* (Ministérielle No. 31). (2020). Ministère de l’Éducation Nationale, de la Jeunesse et des Sports [Official bulletin (Ministerial No. 31)]. https://www.education.gouv.fr/sites/default/files/document/BO_MENJS_31_1313155.pdf-289986.pdf

DeBellis, V. A., & Goldin, G. A. (2006). Affect and Meta-Affect in Mathematical Problem Solving: A Representational Perspective. *Educational Studies in Mathematics*, *63*(2), 131–147. https://doi.org/10.1007/s10649-006-9026-4

Duval, R. (1996). Quel cognitif retenir en didactique des mathématiques [Which cognitive aspects should be retained in the didactics of mathematics?]. *Recherches En Didactique Des Mathématiques*, *16*(3), 349–382. https://revue-rdm.com/1996/quel-cognitif-retenir-en/

Grapin, N., & Mounier, E. (2020). Point de vue didactique sur les évaluations nationales françaises au début de la scolarité obligatoire [A didactic perspective on French national assessments at the beginning of compulsory schooling]. *Revue de Mathématiques pour l’École*, (234), Article 234. https://doi.org/10.26034/vd.rm.2020.1730

Kiwan-Zacka, M., & Roditi, É. (2022). Étude des liens entre pratiques d’enseignement et apprentissages : Le cas des expressions algébriques dans le contexte scolaire libanais [A study of the links between teaching practices and learning: The case of algebraic expressions in the Lebanese school context]. *Recherches En Didactique Des Mathématiques*, *42*(2), 193–239. https://revue-rdm.com/2022/etude-des-liens-entre-pratiques-denseignement-et-apprentissages-le-cas-des-expressions-algebriques-dans-le-contexte-scolaire-libanais/

Martinot, P., Colnet, B., Breda, T., Sultan, J., Touitou, L., Huguet, P., Spelke, E., Dehaene-Lambertz, G., Bressoux, P., & Dehaene, S. (2025). Rapid emergence of a maths gender gap in first grade. *Nature*, *643*(8073), 1020–1029. https://doi.org/10.1038/s41586-025-09126-4

Mounier, É., Beylot, D., Blanchouin, A., Chenevotot, F., Grapin, N., & Ledan, L. (2024). Repérer les démarches en résolution de problèmes d’un élève de grade 2 par l’analyse de ses procédures : Influence de la taille des nombres [Identifying problem-solving approaches of a grade 2 student through the analysis of procedures: Influence of number size]. *Annales de Didactique et de Sciences Cognitives*, (29), 121–159. https://doi.org/10.4000/12ym3

Sayac, N. (2017). *Approche didactique de l’évaluation et de ses pratiques en mathématiques : Enjeux d’apprentissages et de formation* [A didactic approach to assessment and assessment practices in mathematics: Issues for learning and teacher education] [Education]. Université Paris Diderot - Paris 7. Approche didactique de l'évaluation et de ses pratiques en mathématiques: enjeux d'apprentissages et de formation.

Vergnaud, G. (1990). La théorie des champs conceptuels [The theory of conceptual fields]. *Recherches en didactique des mathématiques*, *2–3*(10), 133–170. https://gerardvergnaud.wordpress.com/wp-content/uploads/2021/09/gvergnaud_1990_theorie-champs-conceptuels_recherche-didactique-mathematiques-10-2-3.pdf